\documentclass[12pt]{elsarticle}
\usepackage[utf8]{inputenc}
\usepackage{tikz}
\usepackage{graphicx}
\graphicspath{ {images/} }
\usepackage{caption}
\usepackage{subcaption}
\usepackage{float}
\usepackage[width=150mm,top=35mm,bottom=25mm,bindingoffset=6mm]{geometry}
\usepackage{fancyhdr}
\usepackage{setspace}
\usepackage[utf8]{inputenc}
\usepackage[english]{babel}
\usepackage{enumitem}
\usepackage{graphicx}
\usepackage{amsmath}
\usepackage{amsthm}
\usepackage{amsfonts}
\usepackage{listings}
\usepackage{amssymb}
\usepackage{amsthm}
\theoremstyle{theorem}
\newtheorem{theorem}{Theorem}
\newtheorem{lemma}[theorem]{Lemma}

\title{On Minimal One-One degrees inside Many-One Degrees\tnoteref{t}}
\tnotetext[t]{
Linus Richter worked on this paper
during his past employment at the NUS.
Sanjay Jain, Linus Richter, Frank Stephan and Samuel Alfaro Tanuwijaya were supported
by the grant MOE-000538-01 of the Singapore Ministry of Education.
Additionally, Sanjay Jain is supported
by NUS grant E-252-00-0021-09.
Furthermore, the authors thank Rodney G. Downey, Carl Jockusch
and Illnur I. Batyrshin for discussion about topics of this paper.
}
\author[1]{Sanjay Jain}
\ead{sanjayjain@nus.edu.sg}
\author[2]{Linus Richter}
\ead{linus.richter@flinders.edu.au} 
\author[1,3]{Frank Stephan}
\ead{fstephan@nus.edu.sg}
\author[3]{Samuel Alfaro Tanuwijaya}
\ead{samalfaro@nus.edu.sg}
\author[3]{Xiaoyan Zhang}
\ead{zhangxy@u.nus.edu}
\address[1]{
School of Computing,National University of Singapore, Singapore 117417, Republic of Singapore}
\address[2]{Flinders University, College of Science and Engineering, Level 3,
Tonsley Building 1, 1284 South Road, Tonsley SA 5042, Australia}
\address[3]{Department of Mathematics, National University of Singapore, 10 Lower Kent Ridge Road, S17, Singapore 119076, Republic of Singapore}

\begin{document}

\begin{abstract}
In 1976 D\"egtev showed that for every natural number $k$ there is a recursively
enumerable set such that its many-one degree has a least one-one degree and above
this exactly $k$ minimal one-one degrees; he left the question whether one can have
infinitely many minimal one-one degrees open and this question was subsequently
published by Odifreddi in a 1981 survey and by others. The present work gives an
affirmative answer by constructing such a recursively enumerable set;
the construction is systematic and uses a coordinated array of maximal sets.
\end{abstract}
\maketitle

\section{Introduction}
Post \cite{Po1944} introduced reducibilites such as many-one, one-one and Turing reducibilities in an attempt to find a recursively enumerable degree between the recursive degree and the halting problem. He proved that such a degree exists for many-one and one-one reducibilities. Here we say that $A$ is many-one reducible to $B$ ($A\leq_m B$) if there exists some total recursive function $f$ satisfying $\forall x[x\in A\iff f(x)\in B]$. We say that $A$ one-one reduces to $B$ ($A\leq_1 B$) if $A\leq_m B$ and $f$ witnessing the reduction is one-one. It is readily seen that $\leq_1$ is finer than $\leq_m$. Young \cite{Yo1966b} showed that any many-one degree either consists of a single one-one degree or 
contains infinitely many such degrees. 

Odifreddi \cite{Od1981} surveyed the degree structures that arise from these reducibilites along with their relationships to other reducibilities. For example, Rogers \cite{Ro1967} showed that every many-one degree contains a greatest one-one degree. Dekker and Myhill \cite{DM1960} showed that there are many-one degrees without a least one-one degree.  

In 1976, D\"egtev \cite{De1976} published a paper in which he shows that
for every natural number $k$, there is a recursively enumerable
set $\tilde{A}$ such that:
(i) $\tilde{A}$ has the least one-one degree $A$ inside its many-one degree and 
(ii) the number of one-one degrees $B$ above $A$, inside the many-one
degree of $\tilde{A}$, which are minimal in the sense that there is no one-one
degree $C$ with $A <_1 C <_1 B$, is exactly~$k$.
However, D\"egtev did not obtain a result for the existence of a recursively
enumerable many-one degree with infinitely many minimal one-one degrees. 
Five years later, as this question was still unresolved,
Odifreddi \cite{Od1981} asked 
whether one can also construct a recursively enumerable set $A$ whose $m$-degree
has infinitely many minimal one-one degrees.
Odifreddi confirmed later in \cite{Od1999} and Batyrshin in \cite{Batyrshin} as well as by email in 2026 that the problem was still open.
In this paper we answer Odifreddi's problem in the affirmative by constructing an example of such a degree.
More informations and backgrounds for many-one and one-one degrees may be
found in the textbooks of Downey and Melnikov \cite{DM2026},
Nies \cite{Ni2009}, Rogers \cite{Ro1967}, Odifreddi \cite{Od1989,Od1999}
and Soare {So1987}.

We will fix some notations in the following:
\begin{enumerate}
    \item $\mathbb{N}$ denotes the set of natural numbers $\{0,1,2,\ldots\}$. 
    \item $W_d$ denotes the $d$-th recursively enumerable set, and $\varphi_d$
	  denotes the $d$-th partial recursive function in some acceptable
	  numbering.
    \item For any set $X$, $\overline{X}$ denotes 
$\mathbb{N}-X$, the complement of $X$.
    \item For any sets $A,B$, $A\subseteq^*B$ if for some finite set $D$, $A\subseteq D\cup B$.
    \item For any sets $A,B$, $A\supseteq^*B$ if for some finite set $D$, $A\cup D \supseteq B$.
    \item $K$ is the halting problem.
 \item Fix a recursive bijection $\mathbb{N}\times\mathbb{N}\rightarrow\mathbb{N}$ satisfying $\forall i[j>j'\implies\langle i,j\rangle>\langle i,j'\rangle]$ and $\forall j[i>i'\implies \langle i,j\rangle>\langle i',j\rangle]$. Note that this implies that if $i>i'$ and $j>j'$, then $\langle i,j\rangle>\langle i',j'\rangle$. Via this bijection, we identify every natural number $n$ with a code for pair $\langle i,j\rangle$.
    \item For any $a\in\mathbb{N}$, $D\subseteq \mathbb{N}$, $(a,D)$ denotes $ \{\langle a,d\rangle|d\in D\}$, and for any $n\in\mathbb{N}$, $(a,n)$ denotes $\langle a,n\rangle$
\end{enumerate}

\section{Statement and Proof of Theorem}
\noindent
We first start with a lemma that will be useful in the construction of our main theorem.
\begin{lemma}
There exists a low recursively enumerable set which has an irreducible $m$-degree.
\end{lemma}
\begin{proof}
Every non-recursive recursively enumerable Turing degree contains an irreducible recursively enumerable $m$-degree, see \cite[page 604]{Od1999}. So a low recursively enumerable Turing degree contains an irreducible r.e. $m$-degree. 
\end{proof}
We now state our main theorem and prove it.
\begin{theorem}
    There exists a recursively enumerable $m$-degree $A$ with infinitely many minimal $1$-degrees.
\end{theorem}
\begin{proof} 
We begin by constructing an infinite join of maximal sets $C=\bigoplus_{i=0}^\infty C_i$. Our set $A$ will be equal to $\bigoplus\{B,C_0,C_1,\cdots,C_k,\cdots\}$ where $B$ is low, recursively enumerable, non-recursive, and has an irreducible $m$-degree. Fix $B$ as such.
Let $F$ be recursively approximable function from below
such that for all $x,y,e$, with $x\leq y$ and $e\leq y$, $F(y)>\varphi_e(x)$ whenever $\varphi_e(x)$ is defined.
Then, $F\leq_T  K \equiv B'$ is an increasing function such that $F$ dominates all partial $B$-recursive functions. Let $\{F_s\}_{s\in\omega}$ be its recursive approximation from below which is
increasing and converging pointwise to $F$. We now give the construction of $C$. \\
Our construction of $C$ will modify the construction done in \cite{Yates}. For each $x$, we define the $e$-state of $x$ at stage $s$ to be $\Sigma_{d=0}^e2^{-d-1}W_{d,s}(x)$.
Viewed as a string after the decimal point, the limit of $e$-state of $x$,
as $s$ goes to infinity, gives the membership of $x$ in the $d$-th recursively enumerable set, for $d\leq e$. For example, the $3$-state $.1010$ means $x\in W_0\cap W_2\cap \overline{W_1}\cap\overline{W_3}$. Order the $e$-states (regarded as a binary string) lexicographically (so that $100>010>001$). \\
We will state our construction requirements.\\
\\
\textbf{Requirements.} 

$$N_j^i: \left|\overline{C_i}\right|\geq j$$ $$P_j^i: \overline{C_i}\subseteq^*\overline{W_j}\text{ or }\overline{C_i}\subseteq^*{W_j}$$
	$$Dom_m: a_m > F(a_r), \mbox{ for }r<m$$

\noindent where, $a_{\langle i,j \rangle} $ denotes the $j$-th element of $\overline{C_i}$.  

Below, in stage $s$ of the construction,
when we mention $j$-state of some $y$, we mean $j$-state of $y$
at stage $s$ (this is to simplify notation).

The construction will use sequence markers $\Gamma_0^i,\Gamma_1^i,\cdots$. Let $a_{\langle i,j\rangle}^s$ denote the position of marker $\Gamma_j^i$ at the beginning of stage $s$. The marker $\Gamma_j^i$ moves whenever the requirement $P_j^i$ needs to be satisfied, i.e. if at some stage $s$, $e=\langle i,j\rangle$ is the least for which there exists $n>j$ such that 
$j$-state of $\Gamma^i_n$ is larger than the $j$-state of $\Gamma^i_j$, 
in which case we move $\Gamma_j^i$ to $a_{\langle i,n\rangle}^s$. This move will aim to maximize the $j$-state of $\Gamma_j^i$. In this way, $$\overline{C_i}=\{a_{\langle i,0\rangle},a_{\langle i,1\rangle},\cdots\}$$ where $a_{\langle i,n\rangle}=\lim_s a^s_{\langle i,n\rangle}$. Furthermore, we will arrange so that $\overline{\bigoplus C_i}$ dominates every partial $B$-recursive function by making sure that it dominates $F$. We arrange that for any $\langle i,j\rangle>\langle i',j'\rangle$, $a_{\langle i,j\rangle}>F\left(a_{\langle i',j'\rangle}\right)$. Going forward, this property will be called the \textit{growth condition} of $\overline{C}$. \\
\\
\textbf{Construction.}
\textit{Initialization}. Let $a_0^0,a_1^0,\cdots$ be such that $a^0_{\langle i,j\rangle}=\langle i, j\rangle$ for all $i,j$.\\
\textit{Stage $s=2s'$}. For all $i<s,$ if there is an $n$ such that $a_{\langle i,n\rangle}^{s}\leq F_{s}(a_r^s)$ for some $r<\langle i,n\rangle$, pick $i$ and $n$ such that $\langle i,n \rangle$ is minimal. Then, move all markers $\Gamma_{j'}^{i'}$ with $\langle i',j'\rangle\geq\langle i,n\rangle$ to some $\Gamma^{i'}_{z}$ to preserve $\Gamma_{j'}^{i'}<\Gamma_{j''}^{i''}$ for all $\langle i',j'\rangle<\langle i'',j''\rangle$, and in a way so that $a^{s+1}_{\langle i,n\rangle}>F_s(a_r^{s+1})$ for all $r<\langle i,n\rangle$. This move enumerates elements without a $\Gamma^{i'}_{z}$ marker into $C_{i'}$.\\
\textit{Stage $s=2s'+1$}. 
Pick the least $e=\langle i,j\rangle$ such that for some $k$ satisfying $e<k\leq s'$ and $k=\langle i,n\rangle$, the $j$-state of $a_k^{s}$ is larger than the $j$-state of $a_{e}^{s}$. Choose the least such $k$. Move the marker $\Gamma_j^i$ to the element $a_k^{s}$ and set $a_e^{s+1}=\Gamma_j^i$. Move all markers $\Gamma_{j'}^{i'}$ with $\langle i',j'\rangle>\langle i,j\rangle$ to some $\Gamma^{i'}_{z}$ to preserve $\Gamma_{j'}^{i'}<\Gamma_{j''}^{i''}$ for all $\langle i',j'\rangle<\langle i'',j''\rangle$. This move enumerates elements without a $\Gamma^{i'}_{z}$ marker into $C_{i'}$.\\
\\
We now state some properties of $C$ via a series of lemmas.
\begin{lemma}
For all $i,j$, $\Gamma_j^i$ moves finitely often.   
\end{lemma}
\begin{proof}
    By induction on $\langle i,j\rangle$. Suppose that the lemma is true for all $\langle i',j'\rangle<\langle i,j\rangle$. Fix a stage $s$ such that all $\Gamma_{j'}^{i'}$ with $\langle i',j'\rangle<\langle i,j\rangle$ has stopped moving. Then, $\Gamma_j^i$ moves only when its $j-$state is increased or to dominate $F$. This can only happen finitely many times. 
\end{proof}

Let $a_m=\lim_{s \to \infty} a^s_m$.

\begin{lemma}
    For all $i,j$, $\overline{C_i}\subseteq^*W_j$ or $\overline{C_i}\subseteq^*\overline{W_j}$.
\end{lemma}
\begin{proof}
	By construction, for each $i$, the $j$-state of $a_{\langle i,k \rangle}$, $k \geq j$ are monotonically non-increasing,
and thus $j$-state of $a_{\langle i,k \rangle}$ has a limit, as $k$ goes to infinity.
But, this would be violated if $W_j\cap\overline{C_i}$ and
$\overline{W_j}\cap\overline{C_i}$ are both infinite.
Thus, Lemma holds.
\end{proof}
\begin{lemma} 
For each $i,$ $\overline{C_i}$ and $\overline{\bigoplus C_i}$ dominates every partial $B$-recursive functions.
\end{lemma}
\begin{proof}
Note that by construction, $a_m$ is increasing in $m$.
Also, by even stages in the construction, for all $r,m$ such that $r<m$,
$a_m > F(a_r)$.
Thus, for all but finitely many $m=\langle i, j \rangle$:
$\min\{a_{\langle \langle i, j \rangle +1,0 \rangle },a_{\langle 0, \langle i, j \rangle +1 \rangle}\} 
	> F(a_{\langle i, j \rangle}) > \langle i, a_{\langle i, j \rangle} \rangle$.

Thus, for all but finitely many $m=\langle i, j \rangle$: 
the number of elements smaller than $\langle i, a_{\langle i, j \rangle}\rangle$
can be at most $(\langle i, j \rangle +2)^2$.

Now, for all but finitely many $m=\langle i,j \rangle$:
$\langle i, a_{\langle i, j \rangle} \rangle
\geq a_{\langle i, j \rangle} > F((\langle i, j \rangle+2) ^2) \geq F(j)$.

Thus, $\overline{C_i}$ and
$\overline{\bigoplus C_i}$ dominate all partial $B$-recursive functions.
\end{proof}
\noindent
This ends the construction of $C$. \\
\\
We define $A$ to be the set of $(i,a)$ satisfying $i=0\land a\in B$ or $i=i'+1\land a\in C_{i'}$. Also define $A_n$ to be the set of $(i,a)$ satisfying $i=0\land a\in B$ or $i=1\land a\in C_n$ or $i=i'+2\land a\in C_{i'}$. Intuitively, we think of $A_n$ as joining $C_n$ into $A$ so that for each $n$, $A_n$ codes $\bigoplus(B,C_n, C_0, C_1,\cdots, C_n, \cdots)$.
Now we prove that $A$ satisfies our need.
\begin{lemma}\label{lem-5}
For any $n$, $A_n>_1A$ and $A_n\equiv_m A$. 
\end{lemma}
\begin{proof}
Clearly, $A \leq_1 A_n$.

$A_n\leq_m A$ is easy to see as, $(0,a)$ can be mapped to $(0,a)$,
$(2+i,a)$ can be mapped to $(1+i,a)$, and 
$(1,a)$ can be mapped to $(1+n,a)$.

    Now suppose that $A_n\leq_1A$ witnessed by some 1-1 recursive function $g$. Without loss of generality, assume that for all $z$,
    \[
    \exists k[g(\langle1,z\rangle)=k]\implies\exists k'<k[g(\langle2+n,z\rangle)=k'].
    \]
    \\

Firstly, if infinitely many members of $\bigcup_m(2+m,\overline{C_m})$ or $(1,\overline{C_n})$ are mapped by $g$ into $(0,\overline{B})$, then the condition that $\overline{C}$ dominates every partial $B$-recursive function is violated. So at most finitely many members of $\bigcup_m(2+m,\overline{C_m})$ $\cup$ $(1,\overline{C_n})$ are mapped to $(0,\overline B)$.

Furthermore, suppose that for some $m\neq n$ we have $$g\left((2+m,\overline{C_m})\right)\cap\bigcup_{r\neq m}(1+r,\overline{C_r})$$ is infinite. Then either 

	(i) $g(\langle 2+m,a_{\langle m,i\rangle}\rangle)=\langle 1+r, a_{\langle r,i'\rangle}\rangle$ with $\langle m,i\rangle<\langle r,i'\rangle$ infinitely many times, which violates the growth condition of $\overline{C}$ (as eventually $\langle 1+r,a_{\langle r,i'\rangle}\rangle>\langle 1+r,F(a_{\langle m,i\rangle})\rangle>g(\langle 2+m,a_{\langle m,i\rangle}\rangle)$), or 

	(ii) $g(\langle 2+m, a_{\langle m,i\rangle}\rangle)=\langle 1+r,a_{\langle r,i'\rangle}\rangle$ with $\langle m,i\rangle>\langle r,i'\rangle$ infinitely many times, in which case $g^{-1}$ would violate the growth condition of $\overline{C}$. \\
This implies that $g$ must map $(2+m,\overline{C_m})$ to $(1+m,\overline{C_m})$ for any fixed $m\neq n$ except for finitely many elements.
For similar reasons, $(1,\overline{C_n})$ and $(2+n,\overline{C_n})$ cannot map to $\bigcup_{m\neq n}(1+m,\overline{C_m})$ infinitely often.

Hence, $g\left((1,\overline{C_n})\right)$ and $g\left((2+n,\overline{C_n})\right)$ are contained in $(1+n,\overline{C_n})$ except for finitely many elements. This 
basically gives a 1-1 reduction $C_n\oplus C_n\leq_1 C_n$ (except for finitely
many elements of $C_n \oplus C_n$), which is not possible as $C_n$ is not a cylinder (see \cite{Od1989}, Prop VI.6.13).

So no such witness $g$ exists. Hence $A_n>_1 A$.
\end{proof}
\begin{lemma}\label{lem-6}
    For any $n$, there is no $D\equiv_m A$ such that $A_n>_1D>_1A$.
\end{lemma}
\begin{proof} Fix an $n$.
    Let $D$ be such that $A\leq_1 D\leq_1 A_n$. Let $f$ and $g$ be one-one functions witnessing $A\leq_1 D$ and $D\leq_1 A_n$ respectively. Without loss of generality, assume that $$\exists zg(z)=\langle1,x\rangle\implies\exists z'<z[g(z')=\langle2+n,x\rangle].$$
    \textbf{Claim.} $g(f(\overline{A}))\cap(1, \overline{C_n})$ is finite.
    \begin{proof}
        Suppose not. Then, one of $g(f((0,\overline{B})))$ and $g(f(\bigcup_i(i+1,\overline{C_i})))$ has infinite intersection with $(1,\overline{C_n})$. The first being infinite implies that the image of $\overline{B}$ in $\overline{C_n}$ is cofinal, which contradicts the domination property of $\overline{C}$. The second being infinite implies that both $(2+n,\overline{C_n})$ and $(1,\overline{C_n})$ will be infinite when intersected with $g(f(\overline{A}))$ by the assumption.
However, using argument similar to Lemma~\ref{lem-5},
$g(f(\bigcup_{i \neq n} (i+1,\overline{C_i})))$ cannot have infinite
intersection with either $(2+n,\overline{C_n})$ or $(1,\overline{C_n})$
as otherwise it will violate the growth condition of $\overline{C}$.
	    Thus, $g(f(1+n,\overline{C_n}))$ 
has infinite intersection with both
$(2+n,\overline{C_n})$ and $(1,\overline{C_n})$.
	    Hence, $g(f(1+n,\overline{C_n}))$ 
	    contains almost all of
$(2+n,\overline{C_n}) \cup (1,\overline{C_n})$.
But this allows us to split $\overline{C_n}$ into two infinite parts using a recursive function,
which violates the maximal set property.
\end{proof}

\noindent
    With the claim, we have two cases. Note that the cases are as follows from the fact that $\overline{C_n}$ is cohesive, and that $g(\mathbb{N})\cap(1,\overline{C_n})=g(\overline{D})\cap(1,\overline{C_n})$.\\
    \\
    \textbf{Case 1.} $g(\overline{D})\supseteq^*(1,\overline{C_n})$.\\
    In this case, we claim that $D\equiv_1 A_n$. Since $B$ is a cylinder, let $\psi$ witness that $B \oplus B \leq_1 B$. We also let $\{b_0, ..., b_s, ...\}$ be an infinite recursive subset of $B$ and $\{c_0, ..., c_s, ...\}$ be an infinite recursive subset of the complement of $B$. This exists because $B$ being a cylinder implies that $B$ cannot be simple (i.e. $\overline{B}$ has an infinite r.e. subset if infinite, see \cite{Ro1967}).\\
	Let $k_0$ be such that every element in $g(f(\overline{A}))\cap(1,\overline{C_n})$ has a second component $<k_0$. Furthermore, let $k_1$ be such that for all $m>k_1$, $m\in\overline{C_n}\implies (1,m)\in g(\overline{D})$. Let $k=\max\{k_0,k_1\}$. Therefore the inverse of $g$ forms a one-one map from $(1,\overline{C_n}\cap\{x:x>k\})$ to $\overline{D}$ without overlap with $f(0,\overline{B})$ or
	$f(1+n,\overline{C_n})$. We define a 1-1 recursive map $h$ as follows:$$
    h(x)=\begin{cases}
        f(\langle0,\psi(2y+1)\rangle) & \text{if }x=(0,y),\\
        f(\langle0,\psi(2b_x)\rangle) & \text{if }x=(1,y), y\leq k,\text{ and }y\in C_n,\\
        f(\langle0,\psi(2c_x)\rangle) & \text{if }x=(1,y), y\leq k,\text{ and }y\in\overline{C_n},\\
        f(\langle1+i,y\rangle) & \text{if }x=(2+i,y).\\
        
    \end{cases}$$
	Note that to check $y\in C_n$ for $y\leq k$ is recursive since these require finite information. 

It remains to define $h(x)$ for $x=\langle1,y\rangle$ and $y> k$. In this case, we wait for $g^{-1}(x)$ to converge or $y$ being enumerated into $C_n$. 
If $g^{-1}(x)$ comes first, we let $h(x)=g^{-1}(x)$. If $y$ is enumerated into $C_n$ first, we let $h(x)=f(\langle0,\psi(2b_x)\rangle)$. 
We do the above step, unless $h(x)$ tries to map into a value in the range of 
previously defined $h$. In this case, we know that $y\in C_n$ by our choice of $k$, so we let $h(x)$ to $f(\langle0,\psi(2b_{x'})\rangle)$ which
is not yet in the range of $h$. \\
This $h$ is a witness to $A_n\leq_1 D$.\\
    \\
    \textbf{Case 2.} $g(\overline{D})\cap(1,\overline{C_n})$ is finite.\\
    We claim $D\equiv_1 A$. So for some $k$, if $x>k$, $g(x)\in(1,\mathbb{N})\implies g(x)\in (1,C_n)$. Let $\psi, b_i, c_i$ be as in Case 1.
To reduce $D$ to $A$, given $x$, we first compute $g(x)$. Then let
$$h(x)=\begin{cases}
    \langle0,\psi(2y+1)\rangle & \text{if }g(x)=\langle0,y\rangle,\\
    \langle0,\psi(2b_x)\rangle & \text{if }g(x)=\langle1,y\rangle\text{ and }y\in C_n,\\
    \langle0,\psi(2c_x)\rangle& \text{if }g(x)=\langle1,y\rangle\text{ and }y\in\overline{C_n},\\
    \langle1+i,y\rangle & \text{if }g(x)=\langle2+i,y\rangle.
\end{cases}$$
Note that,
for $\langle 1, y \rangle$ in range of $g$,
deciding whether $y\in C_n$ is recursive, as if $y \in \overline{C_n}$, then $y\leq k$.
Thus, above $h$ is recursive.
This map $h$ witnesses $D\leq_1 A$.
\end{proof}

\begin{lemma}
    $A$ is the bottom element inside its $m$-degree.
\end{lemma}
\begin{proof}

    Let $E\equiv_m A$. Let $f$ and $g$ witness $A\leq_m E$ and $E\leq_m A$ respectively. We make a few observations about the map $g(f(\cdot))$.\\
    \\
     Firstly, if infinitely many members of $(0,\overline{B})$ are mapped into infinitely many of $(1+m,\overline{C_m})$, then the condition that $\overline{C}$ dominates every partial $B$-recursive function is violated. Similarly, if infinitely many members of $(1+m,\overline{C_m})$ are mapped into $(0,\overline{B})$, the same holds. 
Therefore, $g(f((0,\overline B))) \subseteq^* (0,\overline{B})$.
and $g(f(\bigcup_m(1+m,\overline {C_m}))) \subseteq^* \bigcup_m(1+m,\overline {C_m})$.
Thus, by making appropriate modification based on the finitely many exceptions as above,
without loss of generality, one can assume that 
$g(f((0,\overline B))) \subseteq (0,\overline{B})$
and $g(f(\bigcup_m(1+m,\overline {C_m}))) \subseteq \bigcup_m(1+m,\overline {C_m})$.
Note that above also implies that 
$f((0,\overline{B})) \cap f(\bigcup_m(1+m,\overline {C_m}))$ is empty.
	\\
     \\
     Secondly, suppose that there are infinitely many $a\in\bigcup_n(1+n,\overline{C_n})$ satisfying $g(f(a))\neq a$.  Suppose that infinitely many members of $\bigcup_n(1+n,\overline{C_n})$ are mapped to a member of a higher index 
(by index we mean subscript $r$ of $a_r$ such
	that $a=(1+n,a_r)$ as defined in our construction
	of $C_n$ above). In this case the map $g(f(\cdot))$ violates the growth condition
	of $\overline{C}$. So there must be a set $X$ of infinitely many members of $\bigcup_n(1+n,\overline{C_n})$ that are recursively mapped by $g(f(a))$ into a member of a lower index. 
	There are two cases that can happen:\\
     \\
	\textbf{Case 1.} The image $g(f(X)$ contains only finitely many members.\\ This implies the existence of an increasing  sequence (ordered according to the ordering on their indices) of members of $\bigcup_n(1+n,\overline{C_n})$ which is mapped recursively to a recursive image. This violates the domination property of Lemma 4.\\
     \\
	\textbf{Case 2.} The image of $g(f(X))$ is infinite.\\
	Since the image is infinite, we can form a 1-1 inverse partial recursive map which will violate the growth condition of $\overline{C}$.\\
     \\
    So, for all but finitely many $a\in \bigcup_n(1+n,\overline{C_n})$, $g(f(a))=a$.\\
     \\
    We now proceed as in Lemma 6 to construct a one-one recursive map $h$ witnessing $E\geq_1 A$, after which we are done.\\
\noindent
     Let $N_0=\{e:\exists yf(0,y)=e\}$ (which is infinite as $B$ is non-recursive) and $E_0=\{s: \text{the }s\text{-th enumerated member of }N_0\text{ is in } E\}$.
Note that, as $f((0,\overline{B})) \cap f(\bigcup_m(1+m,\overline {C_m}))$ is empty,
$f(\bigcup_m(1+m,\overline {C_m})) \cap N_0$ is empty.

Clearly, $B \leq_m E_0$ by definition. To see $E_0\leq_m B$, given $s$, find the $s$-th enumerated element in $N_0$ and invert $f$ to map it to $B$ or $\overline{B}$.
Thus, since $B$ is a cylinder, $E_0\equiv_1 B \equiv_1 B \oplus B$.
Let $h_1$ witness $B \oplus B\leq_1E_0$. Also, let $h_2$ be the one-one map that,
given $s$, finds the $s$-th enumerated
element of $N_0$. 

To define $h$, we now use the technique of Lemma~\ref{lem-6}.
Let $b_i$ and $c_i$ be as defined in Lemma~\ref{lem-6}.

\noindent For $x=\langle0,x_1\rangle$, let $h(x)=h_2(h_1(2x_1+1))$.

\noindent Let $k$ be the largest $z\in\bigcup_m\{\langle 1+m,y\rangle:y\in\overline{C_m}\}$ such that $g(f(z))\neq z$. Note that if 
$z \in \bigcup_m\{\langle 1+m,y\rangle:y\in\overline{C_m}\}$ and $z>k$, then
	$g(f(z))=z$, and thus $z$ is not in $h((0,\mathbb{N}))$.

For $x=(1+m,y) \leq k$ such that $y \in\overline{C_m}$, let $h(x)= h_2(h_1(2c_y))$.
For $x=(1+m,y)$ such that $x > k$ or $y \not \in C_m$,
let $h(x)=f(x)$ unless $f(x)$ has already been used in the range of $h$
(which would then imply that $y \in C_m$), in which
case we let $h(x)=h_2(h_1(2b_r))$ such that $h_2(h_1(2b_r))$ is not yet in
the range of $h$.

This $h$ would witness $A \leq_1 E$.
\end{proof}
\noindent
This concludes the proof of the main theorem.
\end{proof}

\section{Conclusion}
The structure of the one-one degrees inside many-one degrees is
a long-studied topic since Young's result from 1966 that non-recursive
many-one degrees either consist of a single one-one degree or allow
to embed all countable linear orders of one-one degrees \cite{Yo1966b}.
In 1976 D\"egtev showed that for non-recursive recursively enumerable sets,
either all countable partial orders of $1$-degrees can be embedded into their
$m$-degree or their $m$-degree consists of a single $1$-degree \cite{De1976}.
Recent work generalises this result to all non-recursive degrees
\cite{Batyrshin,Richter}.
Furthermore, D\"egtev investigated the number of minimal and maximal degrees
which can occur inside one $m$-degree. He showed that
for each $k \in {\mathbb N}$ there are r.e.\ $m$-degrees having one
least $1$-degree and exactly $k$ minimal $1$-degrees above it.
He left the question whether there can be infinitely many minimal $1$-degrees
inside an r.e.\ $m$-degree open and Odifreddi included this question in his
1981 survey article on strong degrees \cite{Od1981}.
The present paper solves this open problem
by showing that there are also many-one degrees with
infinitely many minimal one-one degrees inside it.
Cintioli extended these results on the structure inside many-one degrees
with a series of findings employing AI \cite{Cintiolia,Cintiolib}.

\end{document}